\documentclass{article}
\usepackage[margin=1in]{geometry}
\usepackage{amsmath,amssymb,amsthm,graphicx,subcaption}
\usepackage[colorlinks=true,allcolors=black,pdftitle={Can the Plane Be Tiled by Infinitely Many Congruent Strips with No Two in the Same Orientation?},pdfauthor={Miki Imura}]{hyperref}
\newcommand{\R}{\mathbb R}
\newcommand{\vct}[1]{\vec{v}_{#1}}
\newcommand{\fr}[1]{\{#1\}}
\newcommand{\inter}{\operatorname{int}}
\newtheorem{theorem}{Theorem}
\newtheorem{lemma}[theorem]{Lemma}
\newtheorem{proposition}[theorem]{Proposition}
\theoremstyle{definition}
\newtheorem{definition}[theorem]{Definition}
\newtheorem*{question}{Question}

\title{Can the Plane Be Tiled by Infinitely Many Congruent Strips\\with No Two in the Same Orientation?}
\author{Miki Imura}

\date{}
\begin{document}
\maketitle
\begin{abstract}
We construct a tiling of the plane by a countably infinite family of congruent unbounded polygonal strips, no two of which have the same orientation. The construction uses the fractional parts of successive multiples of an irrational number. Replacing the irrational parameter by a rational one yields the wedges of the Modulo Krinkle tilings without offset. We show that these wedge tilings converge locally to the strip tiling as the rational parameter approaches the irrational one.
\end{abstract}

\begin{figure}[htb]
  \centering

\includegraphics[width=\linewidth]{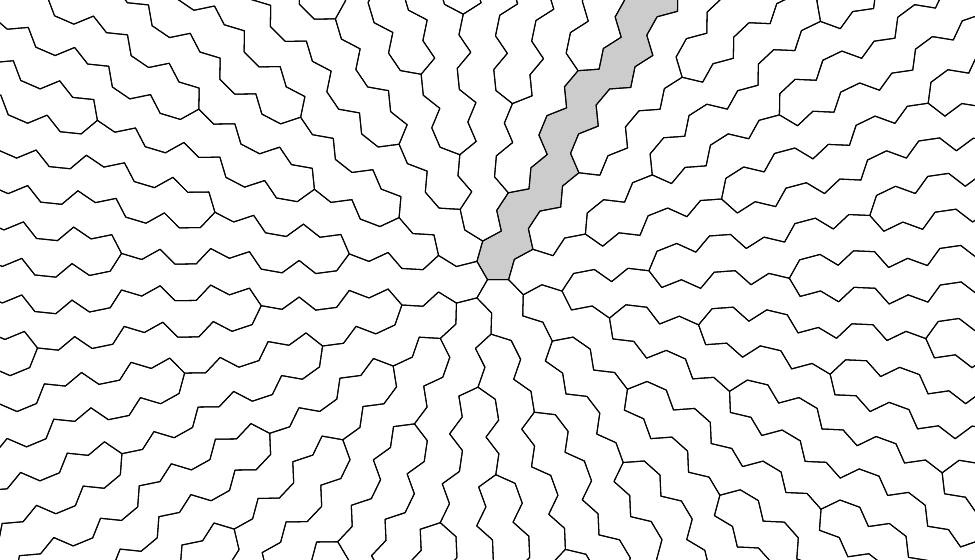}
\caption{A tiling by congruent polygonal strips for $s=(\sqrt5-1)/2$ and $t=3$. The shaded region shows part of a single tile.}
\label{strip-tiling}
\end{figure}
\vspace{-10pt}
\section{Introduction}
Consider the tiling shown in Figure~\ref{strip-tiling}. Starting with the shaded tile, one can identify two congruent tiles by rotating it about the center of the figure. Where, then, do the tiles between them start?

Notice how new tiles start at bends in the boundaries of other tiles. We show how to determine all the starting points and directions using a single sequence.

Here a \emph{strip} is a region that starts at a point or a line segment and extends indefinitely between two polygonal paths. From some point onward, the two paths must be translates of one another. In our construction, this holds after the first step. We call each of the resulting strips an \emph{Infinite Sawtooth}.

We say that two congruent tiles have the same \emph{orientation} if one is a translate of the other.

\begin{definition}\label{def:tiling}
A \emph{tiling} of the plane is a family of nonempty sets $T$ with $T=\overline{\inter T}$ whose union is $\R^2$ and whose interiors are pairwise disjoint. It is \emph{locally finite} if every compact set meets only finitely many tiles.
\end{definition}

We allow unbounded tiles. Under a convention requiring tiles to be compact, the strips in Figure~\ref{strip-tiling} would be excluded.

The Conway--Radin pinwheel tiling~\cite{radin} uses congruent tiles in infinitely many orientations. Yet a single application of the pinwheel substitution already produces two triangles of the same orientation~\cite[Fig.~4]{kaplan}. In the tiling shown in Figure~\ref{strip-tiling}, however, no two tiles have the same orientation.

\section{Construction of the Strips}
Let $t\ge 2$ be an integer and let $\alpha=2\pi/t$. We represent a direction $x$ by the unit vector
\[
  \vct{x}=(\cos\alpha x,\sin\alpha x).
\]
Thus, adding 1 to a direction corresponds to a rotation by $\alpha$. As in~\cite{mk}, a \emph{direction sequence} defines a polygonal path by successively adding the corresponding unit vectors to a given starting point. Here the directions may take real values. All sequences are indexed from 0.

Let $s$ be an irrational number, $0<s<1$, and put $a_j=\fr{js}$, where $\fr{x}=x-\lfloor x\rfloor$. For example, when $s=(\sqrt5-1)/2$, the sequence $(a_j)$ begins as follows, to three decimal places:
\[
  0,\quad 0.618,\quad 0.236,\quad 0.854,\quad 0.472,\quad 0.090,\quad 0.708,\quad 0.326,\quad\ldots
\]
For all integers $i,j\ge0$, let $\ell_{ij}$ and $u_{ij}$ be the unique representatives of $js$ modulo 1 in $[a_i,a_i+1)$ and $(a_i,a_i+1]$, respectively. For $i=3$ in the above example, we obtain
\[
\begin{aligned}
  (\ell_{3j})&=1,\quad 1.618,\quad 1.236,\quad \mathbf{0.854},\quad 1.472,\quad 1.090,\quad 1.708,\quad\ldots\\
  (u_{3j})&=1,\quad 1.618,\quad 1.236,\quad \mathbf{1.854},\quad 1.472,\quad 1.090,\quad 1.708,\quad\ldots
\end{aligned}
\]
Note that the two sequences differ only in the term with index 3.

\begin{figure}[htb]
  \centering

\begin{subfigure}{\dimexpr\textwidth/2\relax}
  \centering
  \includegraphics{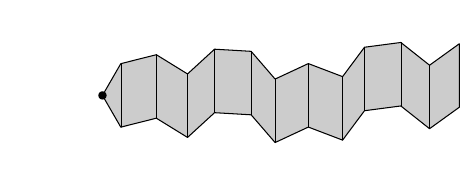}
  \caption{$i=0$}
\end{subfigure}%
\begin{subfigure}{\dimexpr\textwidth/2\relax}
  \centering
  \includegraphics{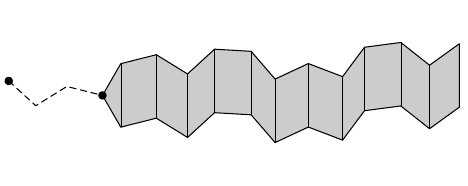}
  \caption{$i=3$}
\end{subfigure}
\caption{The first twelve steps after divergence for $s=(\sqrt5-1)/2$ and $t=3$. The strips are shown at the same scale and orientation, with their points of divergence aligned. The dashed line in (b) shows the common initial path, of which only the endpoint belongs to the strip. The transverse segments join corresponding vertices.}
\label{strips}
\end{figure}

Let $L_i$ and $U_i$ be the polygonal paths determined by the direction sequences $(\ell_{ij})_{j\ge0}$ and $(u_{ij})_{j\ge0}$, respectively. Both paths start at the origin and are parametrized by arc length. They coincide up to the point $F_i=L_i(i)=U_i(i)$. For each real $r\ge i$, join $L_i(r)$ and $U_i(r)$ by a closed line segment. Define
\[
 T_i=\bigcup_{r\ge i}[L_i(r),U_i(r)],\qquad T_{i,b}=R_{b\alpha}T_i\quad (0\le b<t),
\]
where $R_\theta$ denotes rotation about the origin through an angle $\theta$ and $b$ is an integer.

\begin{theorem}\label{thm:main}
The family $(T_{i,b})_{i\ge 0,\,0\le b<t}$ is a locally finite tiling of the plane by congruent strips, no two of which have the same orientation.
\end{theorem}

\begin{lemma}[Congruence]\label{lem:cong}
Each strip is a copy of the Infinite Sawtooth $T_0$. More precisely,
\[
 T_{i,b}=R_{b\alpha}F_i+R_{(b+a_i)\alpha}T_0.
\]
\end{lemma}
\begin{proof}
For every integer $h\ge0$, we have $\ell_{i,i+h}=a_i+a_h$ and $u_{i,i+h}=a_i+u_{0h}$. Adding $a_i$ to each direction rotates every step by $a_i\alpha$. The paths diverge at $F_i$, so translating the rotated strip by $F_i$ gives $T_i$. Applying $R_{b\alpha}$ gives the formula.
\end{proof}

Since the sequences for $i=0$ differ only at $j=0$, we have
\[
 U_0(r)-L_0(r)=\min\{r,1\}(\vct{1}-\vct{0})\qquad(r\ge0).
\]
Thus the two paths are translates of one another after the first step. Their common scalar projection onto $\vct{1/2}$ then increases strictly, since $\cos(\alpha(a_j-1/2))>0$ for $j\ge1$.

\section{Proof of the Tiling Property}\label{sec:proof}
We first consider $t\ge3$. Suppose that all the paths $L_i$ and $U_i$, together with their rotated copies, are drawn simultaneously at unit speed from the origin. At any positive time, the nondegenerate segments joining corresponding points of the paths form the sides of a convex polygon. This observation provides a convenient way of proving the tiling property.

\subsection{The expanding polygon}
For each $j$, let $P_j$ be the regular $t$-gon with vertices $\vct{a_j+b}$, $0\le b<t$, including its interior. For $r=n+q$, where $n$ is a nonnegative integer and $0\le q\le1$, take the Minkowski sum
\[
 K_r=P_0+\cdots+P_{n-1}+qP_n .
\]
Here $A+B=\{x+y:x\in A,\ y\in B\}$ and $K_0=\{0\}$. The definition is unambiguous at integer times. For a unit vector $v$, write
\[
 h_v(r)=\max_{x\in K_r}v\cdot x.
\]
The points attaining this maximum form the supporting face of $K_r$ with outward normal $v$.

\begin{figure}[htb]
  \centering

\begin{subfigure}{\dimexpr\textwidth/3\relax}
  \centering
  \includegraphics{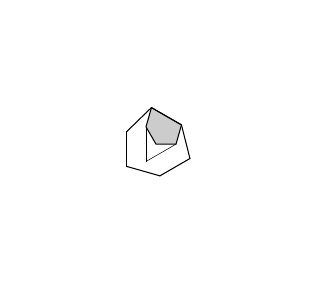}
  \caption{$r=2$}
\end{subfigure}%
\begin{subfigure}{\dimexpr\textwidth/3\relax}
  \centering
  \includegraphics{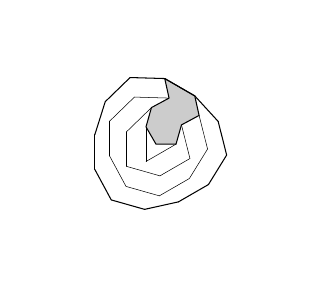}
  \caption{$r=4$}
\end{subfigure}%
\begin{subfigure}{\dimexpr\textwidth/3\relax}
  \centering
  \includegraphics{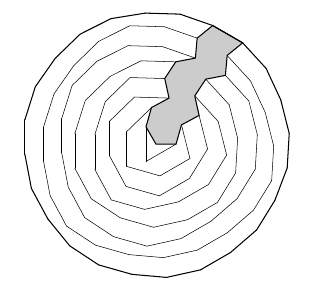}
  \caption{$r=8$}
\end{subfigure}
\caption{Successive polygons for the example in Figure~\ref{strip-tiling}, drawn to the same scale. The shaded region is swept out by one of the sides of the expanding polygon. The fine lines indicate the polygons at earlier integer times.}
\label{polygons}
\end{figure}

\begin{lemma}[Supporting faces]\label{lem:face}
For $v=\vct{a_i+b+1/2}$, the face of $K_r$ with outward normal $v$ is
\[
 R_{b\alpha}[L_i(r),U_i(r)].
\]
It is a side exactly when $r>i$. Every side of $K_r$ arises this way.
\end{lemma}
\begin{proof} The vertices of $P_j$ maximizing the scalar product with $v$ are
\[
 \vct{b+\ell_{ij}}\quad\text{and}\quad \vct{b+u_{ij}}.
\]
Indeed, $v\cdot\vct{b+x}=\cos(\alpha(x-a_i-1/2))$. Since directions differing by $t$ represent the same unit vector, it suffices to choose the representatives of $js$ modulo 1 nearest to $a_i+1/2$. These are $\ell_{ij}$ and $u_{ij}$. They coincide unless $a_j=a_i$, equivalently $j=i$. In that case the entire side joining the two vertices maximizes the scalar product.

The maximizing face of a Minkowski sum is the sum of the maximizing faces, since the projection is linear. Adding their endpoints with the coefficients defining $K_r$ gives the claimed segment.
For $r\le i$ this is a single point. For $r>i$ it is a side. Conversely, every side is obtained in this way, since at least one summand with positive coefficient must have more than one maximizing point.
\end{proof}

Thus the finite part of a tile seen in Figure~\ref{polygons} is the region swept out by one side from the time it first appears.

\subsection{Tiling the plane}
\begin{lemma}[Covering the plane]\label{lem:cover}
For $t\ge3$, the strips $T_{i,b}$ cover $\R^2$.
\end{lemma}
\begin{proof}
Each $P_j$ contains the closed disk of radius $c=\cos(\pi/t)$ centered at the origin, and is contained in the unit disk. Consequently, writing $B_d$ for the closed disk of radius $d$ centered at the origin, we have
\[
 K_r+B_{c(u-r)}\subseteq K_u\subseteq K_r+B_{u-r}\qquad(0\le r\le u).
\]
These inclusions give $B_{cr}\subseteq K_r$ and $0\le h_v(u)-h_v(r)\le u-r$ for every unit vector $v$. For $x\ne0$, put
\[
 r_0=\inf\{r\ge0:x\in K_r\}.
\]
Since $B_{cr}\subseteq K_r\subseteq B_r$, we have $0<r_0<\infty$. By continuity, $v\cdot x\le h_v(r_0)$ for all unit vectors $v$, hence $x\in K_{r_0}$ by the supporting half-plane characterization of compact convex sets.

If $x+B_\varepsilon\subseteq K_{r_0}$ for some $\varepsilon>0$, choose $0<\delta<\min\{\varepsilon,r_0\}$. Then
\[
 v\cdot x+\varepsilon\le h_v(r_0)\le h_v(r_0-\delta)+\delta
\]
for every unit vector $v$. This implies $x\in K_{r_0-\delta}$, a contradiction. Thus $x$ lies on a side of $K_{r_0}$ and belongs to a strip by Lemma~\ref{lem:face}. The origin belongs to $T_0$.
\end{proof}

Since $s$ is irrational, the numbers $a_i$ are distinct in $[0,1)$. Thus different pairs $(i,b)$ give different normals.
\begin{lemma}[Non-overlapping interiors]\label{lem:avoid}
Write $T_v$ for the tile corresponding to the normal $v$. For distinct normals $v,w$, the associated tiles satisfy $T_v\cap\inter T_w=\varnothing$.
\end{lemma}
\begin{proof}
Let $x\in T_v$ and $y\in T_w$. By the definition of the strips and Lemma~\ref{lem:face}, there exist $r,u\ge0$ such that
\[
 x\in K_r,\quad v\cdot x=h_v(r),\qquad
 y\in K_u,\quad w\cdot y=h_w(u).
\]
This also covers the case in which a supporting face is a single point. We claim that
\[
 w\cdot x\le w\cdot y\quad\text{or}\quad v\cdot y\le v\cdot x .
\]
In fact, if $r\le u$, then $w\cdot x\le h_w(r)\le h_w(u)=w\cdot y$. The other inequality follows in the same manner when $u\le r$.

Now suppose that $v\ne w$ and that $x\in T_v\cap\inter T_w$. Taking $y=x+\varepsilon(v-w)$ for a sufficiently small $\varepsilon>0$, we have $y\in T_w$. However,
\[
 v\cdot(y-x)=\varepsilon(1-v\cdot w)>0,\qquad
 w\cdot(y-x)=-\varepsilon(1-v\cdot w)<0,
\]
contradicting both inequalities.
\end{proof}

The argument uses only the monotonicity of the support values, so it also applies when a supporting line remains stationary over a time interval.

\subsection{The case \texorpdfstring{$t=2$}{t = 2}}
Now $P_j=[-\vct{a_j},\vct{a_j}]$. The supporting face formula in Lemma~\ref{lem:face} still holds. For $0<r\le1$, the entire segment $K_r$ maximizes the projection onto either of the two unit normals to $K_r$. For $r>1$, the first two summands are nonparallel segments of positive length, so $K_r$ is a polygon with nonempty interior.

For a unit vector $v$ making an angle $\theta$ with the horizontal axis, the increase in $h_v$ during step $j$ is $d_j=|\cos(\pi js-\theta)|$. Writing $A=\pi js-\theta$, the sine subtraction formula gives
\[
 |\sin\pi s|=|\sin(A+\pi s)\cos A-\cos(A+\pi s)\sin A|
 \le d_j+d_{j+1}.
\]
Hence $B_{n|\sin\pi s|}\subseteq K_{2n}$. Since $0\le h_v(u)-h_v(r)\le u-r$ for $u\ge r$, the first-arrival argument of Lemma~\ref{lem:cover} applies to every point outside $K_1$. The first step of $T_{0,0}$ already covers $K_1$.

\begin{figure}[htb]
  \centering

\begin{subfigure}{\dimexpr\textwidth/3\relax}
  \centering
  \includegraphics{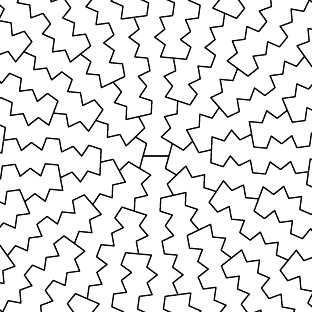}
  \caption{$t=2$}
\end{subfigure}%
\begin{subfigure}{\dimexpr\textwidth/3\relax}
  \centering
  \includegraphics{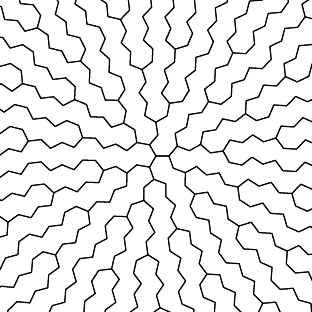}
  \caption{$t=3$}
\end{subfigure}%
\begin{subfigure}{\dimexpr\textwidth/3\relax}
  \centering
  \includegraphics{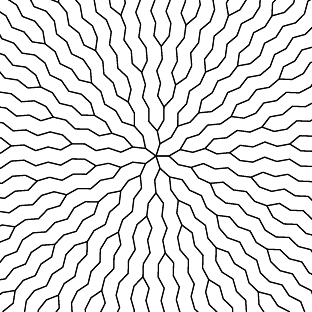}
  \caption{$t=5$}
\end{subfigure}
\caption{Three tilings obtained from the same sequence, with $s=\sqrt2-1$. In (a) the first step of each strip gives a straight segment across its starting end.}
\end{figure}
\vspace{-10pt}
\subsection{Completion of the proof}
\begin{proof}[Proof of Theorem~\ref{thm:main}]
Lemma~\ref{lem:cong} gives congruence. The strips cover the plane by Lemma~\ref{lem:cover} and the preceding argument for $t=2$. Lemma~\ref{lem:avoid} applies in both cases.

In both cases, every fixed disk centered at the origin lies in the interior of $K_r$ for all sufficiently large $r$. A fixed disk can therefore meet a supporting face only up to some finite time. Since only finitely many strips have started by then, the family is locally finite.

The same argument gives local finiteness of the pieces swept out in individual steps. For $t\ge3$ the first step after divergence sweeps out a nondegenerate triangle. For $t=2$ it gives a segment contained in the next piece. Every subsequent step sweeps out a nondegenerate parallelogram, since the transverse segment translates with strictly increasing projection onto the normal. Thus each strip is a locally finite union of nondegenerate closed polygons. It is therefore closed and equal to the closure of its interior.

It remains to check that the rotation angle of each copy relative to $T_0$ is well defined. For $x\in T_0$, we have $x\cdot\vct{1/2}\to+\infty$ as $\lVert x\rVert\to\infty$. Indeed, each bounded time interval sweeps out a bounded set, and at time $r$ this projection equals $h_{\vct{1/2}}(r)$, which tends to $+\infty$ as $r\to\infty$. If a nontrivial rotation about $C$ preserved $T_0$, we could choose $x\in T_0$ so far from $C$ that every iterate $x_n$ of $x$ satisfies $(x_n-C)\cdot\vct{1/2}\ge 1$, since all iterates are equally far from $C$. But the averages of $x_n-C$ tend to zero by the geometric sum formula, a contradiction. Thus two copies with different rotation angles cannot be translates.

By Lemma~\ref{lem:cong} and the distinctness of the $a_i$ in $[0,1)$, the orientations $(b+a_i)\alpha$ are pairwise distinct.
\end{proof}

By Weyl's equidistribution theorem~\cite{weyl}, these orientations
are uniformly distributed in $[0,2\pi)$ when we list all $t$ copies
for each $i=0,1,\ldots$ in turn.

\section{Relation to Modulo Krinkle Tilings}
\subsection{The rational case}
What happens if we replace $s$ by a rational number? Let $s=m/k$, where $0<m<k$ and $\gcd(m,k)=1$. The two direction sequences for $i=0$ now differ at every $k$th step, beginning at $j=0$. Each time they differ, the distance between corresponding vertices increases by the same amount. Following~\cite{mk}, we call the resulting region a \emph{wedge}.

For example, let $s=3/7$. Multiplying the directions by 7 and taking the unit angle to be $2\pi/(7t)$, we obtain
\[
\begin{aligned}
 (7\ell_{0j})&=0,3,6,2,5,1,4,\ 0,3,6,2,5,1,4,\ \ldots\\
 (7u_{0j})&=7,3,6,2,5,1,4,\ 7,3,6,2,5,1,4,\ \ldots
\end{aligned}
\]
These are precisely the lower and upper boundary sequences of wedge 0 in the Modulo Krinkle construction~\cite{mk} with $(m,k,n)=(3,7,7t)$.

\begin{figure}[htb]
  \centering

\begin{subfigure}{\dimexpr\textwidth/2\relax}
  \centering
  \includegraphics{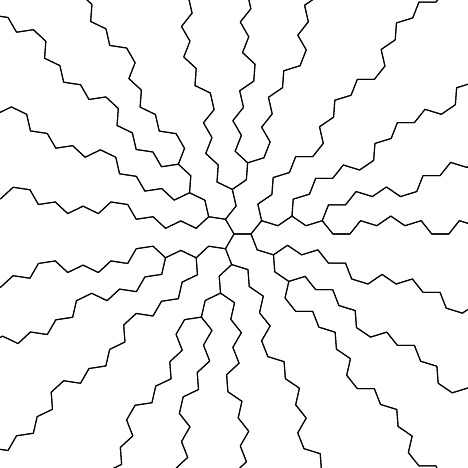}
  \caption{Wedges}
\end{subfigure}%
\begin{subfigure}{\dimexpr\textwidth/2\relax}
  \centering
  \includegraphics{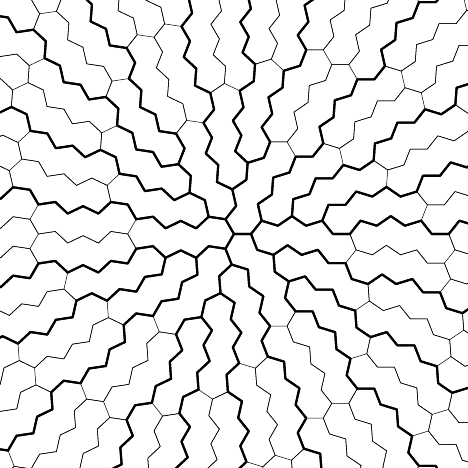}
  \caption{Subdivision into tiles}
\end{subfigure}
\caption{The same portion of a tiling for $s=3/7$ and $t=3$. The heavy lines in (b) show the boundaries retained in (a). The parameters in the original notation are $(3,7,21)$.}
\label{wedges}
\end{figure}

\begin{proposition}[Wedge tilings]\label{prop:wedge}
For $s=m/k$ in lowest terms, the $tk$ regions $T_{i,b}$ with $0\le i<k$ and $0\le b<t$ form a tiling by congruent wedges.
\end{proposition}
\begin{proof}
For $0\le i<k$, the paths $L_i$ and $U_i$ first diverge at time $i$. The identities in Lemma~\ref{lem:cong} hold for these indices even when $h$ is a multiple of $k$, so the wedges are congruent. Since $a_{i+k}=a_i$, we have $L_{i+k}=L_i$ and $U_{i+k}=U_i$. In particular, $T_{i+k}\subseteq T_i$.

For the normal $\vct{a_i+b+1/2}$, a summand $P_j$ with positive coefficient contributes a segment precisely when $j\equiv i\pmod k$. These segments are parallel, with the same orientation from lower to upper endpoint. Their weighted sum, together with the remaining maximizing vertices, gives exactly the face in Lemma~\ref{lem:face}. Every side occurs for one of the indicated $tk$ distinct normals. The covering and non-overlap arguments of Section~\ref{sec:proof} therefore apply unchanged. At a repeated phase the swept piece is a trapezoid for $t\ge3$. For $t=2$ it is a segment contained in the following parallelogram. As before, the inradius bounds give local finiteness of the pieces, so each wedge is the closure of its interior.
\end{proof}

In the terminology of~\cite{mk}, the \emph{front} is the upper boundary of the region formed by the wedges placed so far. To compare the two placement rules, write $p_j=jm\bmod k$ and $h=p_i$ for $0\le i<k$. In units of $2\pi/(tk)$ the two direction sequences are
\[
 k\ell_{ij}=p_j+k\mathbf{1}_{\{p_j<h\}},\qquad
 ku_{ij}=p_j+k\mathbf{1}_{\{p_j\le h\}}.
\]
Here $\mathbf{1}$ denotes the indicator of the stated condition. The lower sequence for $h=0$ is the base sequence. Passing from the first sequence to the second replaces every occurrence of $h$ by $h+k$, exactly the update of the front in~\cite{mk}. For $h<k-1$ the resulting sequence is the first sequence for $h+1$. The first occurrence of $h$ is at step $i$, so the placement rule starts wedge $h$ at $F_i$. Thus the positions as well as the orientations agree with those in the construction without offset.

\subsection{Subdivision of a wedge}
Write $e_j=\vct{a_j}$, $D=\sum_{j=0}^{k-1}e_j$ and $\delta=\vct{1}-\vct{0}$. Let $Q$ be the Modulo Krinkle prototile bounded by the two paths starting at the origin with step sequences
\[
 (e_0,e_1,\ldots,e_{k-1},e_0+\delta),\qquad
 (e_0+\delta,e_1,\ldots,e_{k-1},e_0).
\]
\begin{proposition}[Subdivision]\label{prop:subdivision}
The translates $Q+pD+q\delta$, for integers $p\ge0$ and $0\le q\le p$, tile the wedge $T_0$.
\end{proposition}
\begin{proof}
At the start of period $p$, the lower and upper paths of the wedge are at $pD$ and $pD+p\delta$, respectively. At a fraction $\lambda\in[0,1]$ of the first step of this period, the cross section of the wedge is
\[
 \{pD+\lambda e_0+x\delta:0\le x\le p+\lambda\}.
\]
In the transverse coordinate $x$, the initial triangles of row $p$ and the final triangles of the preceding row give, respectively,
\[
 [q,q+\lambda]\quad(0\le q\le p),\qquad
 [q+\lambda,q+1]\quad(0\le q<p).
\]
For $p=0$ only the first family occurs. Together they partition $[0,p+\lambda]$ up to common endpoints. During the remaining steps, the parallelograms of row $p$ similarly partition $[0,p+1]$.

For $t\ge3$, projection onto $\vct{1/2}$ increases strictly along the wedge paths, so distinct times give disjoint cross sections. For $t=2$, the projection is constant during the first step of each period and strictly increasing elsewhere. The initial and final triangles then collapse to segments in the adjacent parallelograms of the same tile. They therefore introduce no overlap of interiors. This proves the subdivision in both cases.
\end{proof}

Figure~\ref{wedges} shows the subdivision for $t=3$. The construction with offset in~\cite{mk} uses a different closing rule and is not considered here.

\section{From Wedges to Strips}
\begin{figure}[htb]
  \centering

\begin{subfigure}{\dimexpr\textwidth/2\relax}
  \centering
  \includegraphics{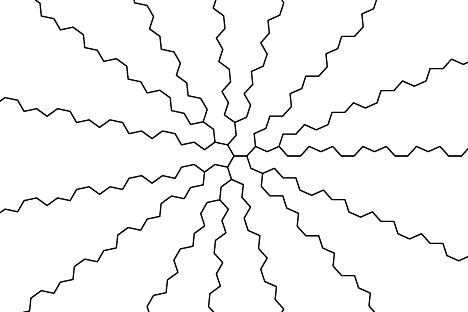}
  \caption{$s=\frac{2}{5}$}
\end{subfigure}%
\begin{subfigure}{\dimexpr\textwidth/2\relax}
  \centering
  \includegraphics{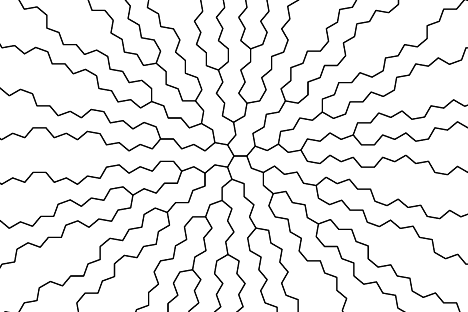}
  \caption{$s=\frac{5}{12}$}
\end{subfigure}\par\medskip
\begin{subfigure}{\dimexpr\textwidth/2\relax}
  \centering
  \includegraphics{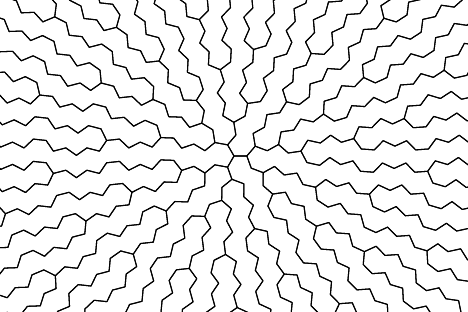}
  \caption{$s=\frac{12}{29}$}
\end{subfigure}%
\begin{subfigure}{\dimexpr\textwidth/2\relax}
  \centering
  \includegraphics{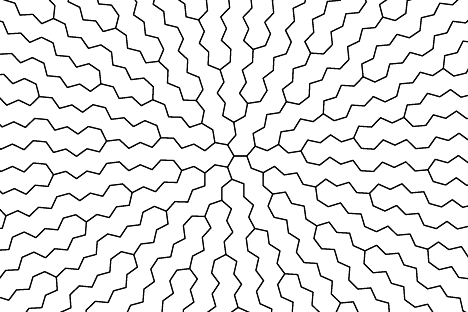}
  \caption{$s=\sqrt2-1$}
\end{subfigure}
\caption{Successive rational approximations and the limiting tiling for $t=3$. The edge length, origin and orientation of the first edge are fixed throughout.}
\label{limit}
\end{figure}

In Figure~\ref{wedges}(b), suppose that we erase all the edges inside each wedge. We can then vary $m$ and $k$ while keeping $t$ fixed. Figure~\ref{limit} shows what happens when the fractions $m/k$ approach $\sqrt2-1$.

Let $s_n=m_n/k_n$ be rational numbers in $(0,1)$ in lowest terms tending to an irrational $s\in(0,1)$. Fix $t\ge2$. Write $T_{i,b}^{(n)}$ for the wedge with parameters $s_n,t$ and $T_{i,b}$ for the strip with parameters $s,t$. We match tiles by the same pair $(i,b)$, using the index of first divergence rather than the order of the wedges around the origin. We describe convergence in terms of distances between corresponding tiles and their boundaries.

\begin{proposition}[Local convergence]\label{prop:limit}
For every $R,\varepsilon>0$, the following inclusions hold for all sufficiently large $n$, simultaneously for $0\le i<k_n$ and $0\le b<t$:
\[
 T_{i,b}\cap B_R\subseteq T_{i,b}^{(n)}+B_\varepsilon,\qquad
 T_{i,b}^{(n)}\cap B_R\subseteq T_{i,b}+B_\varepsilon.
\]
For these $n$, no strip with $i\ge k_n$ meets $B_R$. The same inclusions hold for the boundaries of the corresponding tiles.
\end{proposition}
\begin{proof}
Choose an even integer $N$ such that $K_N$ contains $B_{R+1}$ in its interior for $s$ and all parameters sufficiently close to $s$. This follows from the inradius bounds of Section~\ref{sec:proof}, since $|\sin\pi s|>0$ for $t=2$. By nesting, no supporting face at time $r\ge N$ meets $B_{R+1}$.

Since $s$ is irrational, $k_n\to\infty$. Take $n$ large enough that $k_n>N$. The first $N$ fractional parts $a_0,\ldots,a_{N-1}$ are distinct, and only $a_0$ is zero. Each varies continuously at $s$, so their order is unchanged for all sufficiently large $n$. Thus the choices of whether to add 1 in forming $\ell_{ij}$ and $u_{ij}$ agree for all $i,j<N$. The corresponding vertices converge, and by linear interpolation so do the paths, uniformly on $[0,N]$.

For $i<N$, match points of the two tiles by using the same time $r\in[i,N]$ and the same interpolation parameter along the joining segment. The distance between matched points is bounded by the larger of the two endpoint errors. Since there are only finitely many indices $i<N$ and rotations preserve distances, we can make all these distances less than $\min\{\varepsilon,1/2\}$ simultaneously. This proves both inclusions for the tiles.

Up to time $N$ there is no repeated phase in either construction. For each $i<N$, the common projection of the two paths onto the corresponding normal increases strictly on $[i+1,N]$. Thus within $B_{R+1}$ the boundary of each tile is traced by its two paths from divergence onward, including the initial segment for $t=2$. A boundary point in $B_R$ matches a point on the corresponding path at the same time. Since the distance is less than $1/2$, the matched point lies in $B_{R+1}$ and hence on the corresponding boundary. This proves the boundary inclusions in both directions.
\end{proof}

The construction presented here relies on unbounded tiles. This raises a natural question.

\begin{question}
Can the plane be tiled by congruent bounded tiles, no two of which have the same orientation?
\end{question}

\section*{Acknowledgments}
The author used ChatGPT (OpenAI) to assist in developing and checking the proofs and in preparing the manuscript. The author takes full responsibility for the mathematical content.

\end{document}